\documentclass[11pt]{article}
\usepackage[letterpaper,margin=1in]{geometry}
\usepackage{amsmath,amssymb,amsthm,mathtools}
\usepackage{booktabs,array}
\usepackage{tikz-cd,pgfplots}
\pgfplotsset{compat=1.18}
\usepackage[colorlinks=true,linkcolor=blue!55!black,citecolor=blue!55!black,urlcolor=blue!55!black]{hyperref}
\usepackage{microtype}
\usepackage{capt-of}
\newtheorem{theorem}{Theorem}[section]
\newtheorem{proposition}[theorem]{Proposition}
\newtheorem{lemma}[theorem]{Lemma}
\newtheorem{corollary}[theorem]{Corollary}
\theoremstyle{definition}
\newtheorem{definition}[theorem]{Definition}

\newtheorem{hypothesis}[theorem]{Hypothesis}
\theoremstyle{remark}

\newcommand{\Z}{\mathbb Z}
\newcommand{\R}{\mathbb R}
\newcommand{\C}{\mathbb C}
\newcommand{\HH}{\mathbb H}
\newcommand{\CP}{\mathbb{CP}}
\newcommand{\Pin}{\operatorname{Pin}}
\newcommand{\Spin}{\operatorname{Spin}}
\newcommand{\SW}{\operatorname{SW}}
\newcommand{\res}{\operatorname{res}}
\newcommand{\tr}{\operatorname{tr}}
\newcommand{\s}{\mathfrak s}

\newcommand{\arxiv}[1]{\href{https://arxiv.org/abs/#1}{arXiv:#1}}

\DeclareMathOperator{\ind}{ind}
\allowdisplaybreaks[2]
\title{Seiberg--Witten simple type and the geography of spin four-manifolds}
\author{
  Tianyue Liu\\
  \small University of Science and Technology of China\\
  \small \href{mailto:lty368@ustc.edu.cn}{\texttt{lty368@ustc.edu.cn}}
  \and
  Yingdi Qin\\
  \small Shanghai Institute for Mathematics and Interdisciplinary Sciences\\
  \small \href{mailto:yqin@simis.cn}{\texttt{yqin@simis.cn}}
}
\date{December 15, 2026}
\begin{document}
\maketitle
\begin{abstract}
Let $X$ be a closed, connected, smooth spin four-manifold with $b_1(X)=0$
and intersection form $2k(-E_8)\oplus lH$. We prove that if
$k\equiv4\pmod8$ and $l=2k+3$, then the Seiberg--Witten invariant of the
spin-induced $\Spin^c$ structure is nonzero. Combining this result
with the simple type theorem of He--Li--Wang, we obtain
\[
l\geq 2k+4\qquad\text{for }k\equiv4\pmod8.
\]
This strengthens the Hopkins--Lin--Shi--Xu bound by one hyperbolic
summand for infinitely many values of $k$ and establishes the $11/8$
conjecture for $|\sigma(X)|\leq64$ when $b_1(X)=0$. The proof
combines a transfer identity in $\Pin(2)$-equivariant stable cohomotopy
with an equivariant real $K$-theory calculation of Hopkins--Lin--Shi--Xu.
We further show that the resulting bound is optimal among obstructions
obtained from a single Furuta--Mahowald class and the vanishing of its
ordinary Hurewicz image after circle restriction in positive expected
dimension.
\end{abstract}
\tableofcontents

\section{Introduction}

A central problem in the topology of smooth four-manifolds is to
determine how small the second Betti number can be for a given
signature. For a closed, oriented four-manifold $X$, the second
Betti number $b_2(X)$ is the rank of the intersection form, and
the signature $\sigma(X)$ is the difference between the numbers
of positive and negative eigenvalues. Thus $b_2(X)\geq|\sigma(X)|$.
For smooth spin four-manifolds, Matsumoto's $11/8$ conjecture~\cite{Matsumoto}
predicts the stronger inequality
\[
 b_2(X)\geq \frac{11}{8}|\sigma(X)|.
\]
Connected sums of K3 surfaces attain equality.

The first case in which the bound of Hopkins, Lin, Shi, and Xu
\cite{HLSX} falls short of the conjecture occurs at
$|\sigma(X)|=64$. Their bound allows $b_2(X)=86$, whereas the
conjecture predicts a minimum of $88$, attained by the connected
sum of four K3 surfaces.

We prove that $88$ is indeed the minimum for closed, connected,
smooth spin four-manifolds with $b_1(X)=0$ and $|\sigma(X)|=64$.
More generally, we improve the lower bound on $b_2(X)$ by two
for infinitely many signatures. The proof combines a nonvanishing
result for the Seiberg--Witten invariant with the simple type
theorem of He, Li, and Wang~\cite[Corollary~1.3]{HLW}.

\subsection{The \texorpdfstring{$11/8$}{11/8} conjecture and previous results}\label{sec:previous}

In the simply connected case, the geography problem asks which
intersection forms occur on closed, smooth spin four-manifolds.
Choose the orientation of $X$ so that $\sigma(X)\leq0$. For a closed,
simply connected, smooth spin four-manifold, Donaldson's diagonalization
theorem~\cite{Donaldson} rules out nonzero definite forms.
Rokhlin's theorem~\cite{Rokhlin} and the classification of indefinite
even unimodular forms then give
\begin{equation}\label{eq:form}
 Q_X\cong 2k(-E_8)\oplus lH,\qquad
 H=\begin{pmatrix}0&1\\1&0\end{pmatrix},\qquad k,l\geq0.
\end{equation}
Here $E_8$ denotes the positive definite even unimodular lattice of rank
eight. We refer to $lH$ as the hyperbolic summand. In these coordinates,
\[
 \sigma(X)=-16k,\qquad b^+(X)=l,\qquad b_2(X)=16k+2l.
\]
Thus the $11/8$ inequality takes the form $l\geq3k$. Conversely,
every pair with $l\geq3k$ is realized by the connected sum of $k$
copies of K3 and $l-3k$ copies of $S^2\times S^2$, with $S^4$
representing the zero form.

Furuta's $10/8$ theorem gives $l\geq2k+1$ for $k>0$~\cite{Furuta}.
The key observation is that finite-dimensional approximation of the
spin monopole map produces a normalized $\Pin(2)$-equivariant stable
map between representation spheres, called a \emph{Furuta--Mahowald
class} of level $(k,l)$ (see \eqref{eq:norm}). Hopkins, Lin, Shi, and
Xu (HLSX) determined exactly when such a class exists
\cite[Theorems~1.12 and~1.21]{HLSX}. Throughout, references to HLSX
follow the published numbering. For $k\geq2$, their criterion is
$l\geq L(k)$, where
\begin{equation}\label{eq:old}
 L(k)=2k+\delta(k),\qquad
 \delta(k)=\begin{cases}
 2& k\equiv1,2,5,6\pmod8,\\
 3& k\equiv3,4,7\pmod8,\\
 4& k\equiv0\pmod8.
 \end{cases}
\end{equation}
The existence of a Furuta--Mahowald class of level $(k,l)$ is necessary
for a closed, simply connected, smooth spin four-manifold to realize
the form \eqref{eq:form}.
Our approach exploits an additional constraint on classes arising
from monopole maps. Restriction to the gauge circle recovers the
Bauer--Furuta invariant, whose ordinary Hurewicz image determines
the Seiberg--Witten invariant~\cite{BF}. When $b^+(X)>1$, Seiberg--Witten
simple type forces the latter invariant to vanish in positive expected
dimension.

For example, $L(4)=11$, so a normalized class exists at $(4,11)$.
The corresponding form $8(-E_8)\oplus 11H$ has $|\sigma(X)|=64$ and
$b_2(X)=86$. We show that any such manifold realizing this form would have
a nonzero Seiberg--Witten invariant in expected dimension four,
contradicting simple type.

Witten's physical interpretation of monopole
theory suggested that Seiberg--Witten invariants should vanish
in positive expected dimension~\cite[Section~5]{Witten}.
Taubes proved simple type for symplectic four-manifolds $X$ with
$b^+(X)>1$~\cite{Taubes,TaubesGr}. Kato--Nakamura--Yasui established mod-$2$
simple type under cohomological hypotheses~\cite{KNY}, and Baraglia
obtained more general mod-$2$ vanishing results for spin structures
\cite{Baraglia}. He--Li--Wang recently proved the Seiberg--Witten simple
type conjecture~\cite[Theorem~1.2 and Corollary~1.3]{HLW}. Their theorem allows us to turn
nonvanishing of the ordinary Seiberg--Witten invariant into a
new constraint on the geography of spin four-manifolds.

\subsection{Main results}

 We write $\s_0$ for the $\Spin^c$
structure induced by a chosen spin structure.

\begingroup
\renewcommand{\thetheorem}{\Alph{theorem}}
\begin{theorem}[Nonvanishing]\label{thm:intro-nonvanishing}
Let $X$ be a closed, connected, oriented, smooth spin four-manifold
with $b_1(X)=0$ and intersection form \eqref{eq:form}. If
$k\equiv4\pmod8$ and $l=2k+3$, then
\[
 \SW_X(\s_0)\ne0.
\]
\end{theorem}

At these levels the expected dimension is
\[
 d_X(\s_0)=4k-l-1=2k-4>0.
\]
The invariant in Theorem~\ref{thm:intro-nonvanishing} is therefore
the evaluation of $u^{k-2}$ on the moduli space, where $u$ is the
degree-two class associated with a point of $X$. Since $b^+(X)=2k+3>1$,
the simple type theorem of He--Li--Wang (Theorem~\ref{thm:st})
forces this evaluation to vanish. This gives the following improvement.

\begin{corollary}[Geography bound]\label{cor:intro-bound}
Let $X$ be a closed, connected, oriented, smooth spin four-manifold
with $b_1(X)=0$ and intersection form \eqref{eq:form}.
If $k\equiv4\pmod8$, then
\[
 l\geq2k+4,\qquad\text{or equivalently}\qquad
 b_2(X)\geq\frac{10}{8}|\sigma(X)|+8.
\]
\end{corollary}

We prove Corollary~\ref{cor:intro-bound} in Section~\ref{sec:general}.
The proof of Theorem~\ref{thm:intro-nonvanishing} is independent of
the simple type theorem.

\begin{corollary}[The $11/8$ inequality for $|\sigma|\leq64$]\label{cor:intro-small}
Let $X$ be a closed, connected, smooth spin four-manifold with
$b_1(X)=0$ and $|\sigma(X)|\leq64$. Then
\[
 b_2(X)\geq\frac{11}{8}|\sigma(X)|.
\]
\end{corollary}

\begin{proof}
By Rokhlin's theorem, we may orient $X$ so that $\sigma(X)=-16k$
with $0\leq k\leq4$. The case $k=0$ is immediate. For $k>0$,
the intersection form is indefinite. Indeed, if it were negative
definite, $Y=X\#(S^2\times S^2)$ would satisfy $b^+(Y)=1$,
contrary to Furuta's bound $b^+(Y)\geq2k+1$~\cite{Furuta}.
The even unimodular form on $H_2(X;\Z)$ modulo torsion therefore
has the form \eqref{eq:form}, with $l=b^+(X)$.
For $k=1,2,3$, the bounds of Furuta and HLSX give $l\geq3k$.
For $k=4$, Corollary~\ref{cor:intro-bound} gives $l\geq12=3k$.
\end{proof}

\paragraph{Remark}
For simply connected smooth spin four-manifolds with $|\sigma(X)|\leq64$,
Corollary~\ref{cor:intro-small} and the connected sums of K3 surfaces
and $S^2\times S^2$ described in Section~\ref{sec:previous} show that
the forms \eqref{eq:form} occur exactly when $l\geq3k$.

For $k\geq2$, write the resulting lower bound as $l\geq L_{\mathrm{ST}}(k)$,
where
\begin{equation}\label{eq:newbound}
 L_{\mathrm{ST}}(k)=L(k)+
 \begin{cases}
 1& k\equiv4\pmod8,\\
 0& \text{otherwise}.
 \end{cases}
\end{equation}
The additional pairs excluded by Corollary~\ref{cor:intro-bound} are precisely
$(k,l)=(8m+4,16m+11)$ for $m\geq0$.
Figure~\ref{fig:bounds} highlights the first two, $(4,11)$ and
$(12,27)$. Table~\ref{tab:spin-bounds} compares the Furuta--HLSX bound
and $L_{\mathrm{ST}}(k)$ with the conjectural value $3k$.
For $k=1$, we set $L(1)=L_{\mathrm{ST}}(1)=3$ by Furuta's theorem.
\begin{figure}[p]
\centering

\begin{tikzpicture}[x=1cm,y=0.23cm,
    every node/.style={font=\small}]

\colorlet{knowncolor}{green!55!black}
\colorlet{excludedcolor}{gray!55}
\colorlet{newcolor}{blue!75!black}
\colorlet{opencolor}{orange!65!black}
\tikzset{
    realized/.style={rectangle,fill=knowncolor,inner sep=0pt,minimum size=3.8pt},
    unresolved/.style={circle,draw=opencolor,fill=white,line width=.7pt,
                       inner sep=0pt,minimum size=3.9pt}}

\fill[green!6]
    (0,0)--(12.67,38)--(0,38)--cycle;

\foreach \j in {0,6,12,18,24,30,36}{
    \draw[gray!18] (0,\j)--(12.8,\j);
    \node[left] at (0,\j) {$\j$};
}

\foreach \k in {1,...,12}{
    \draw[gray!12] (\k,0)--(\k,38);
    \node[below] at (\k,0) {$\k$};
}

\draw[->,thick] (0,0)--(13,0)
    node[right] {$k$};
\draw[->,thick] (0,0)--(0,39)
    node[above] {$l$};

\draw[knowncolor,thick,dashed]
    (0,0)--(12.67,38);

\draw[gray!75!black,thick]
    (1,3)--(2,6)--(3,9)--(4,11)
    --(5,12)--(6,14)--(7,17)--(8,20)
    --(9,20)--(10,22)--(11,25)--(12,27);

\foreach \k/\oldbound/\newbound in {
    1/3/3,
    2/6/6,
    3/9/9,
    4/11/12,
    5/12/12,
    6/14/14,
    7/17/17,
    8/20/20,
    9/20/20,
    10/22/22,
    11/25/25,
    12/27/28
}{
    \pgfmathtruncatemacro{\maxl}{3*\k+2}
    \pgfmathtruncatemacro{\conjbound}{3*\k}

    \foreach \j in {0,...,\maxl}{

        \ifnum\j<\oldbound
            \fill[excludedcolor]
                (\k,\j) circle[radius=1.4pt];

        \else\ifnum\j<\newbound
            \draw[newcolor,fill=white,thick]
                (\k,\j) circle[radius=3.1pt];
            \fill[newcolor] (\k,\j) circle[radius=1.6pt];

        \else\ifnum\j<\conjbound
            \node[unresolved] at (\k,\j) {};

        \else
            \node[realized] at (\k,\j) {};
        \fi\fi\fi
    }
}

\draw[newcolor,thick,<-]
    (3.9,11.35)--(3.25,15.5)
    node[above,inner sep=1.5pt] {$(4,11)$};

\draw[newcolor,thick,<-]
    (12.14,26.7)--(12.7,24.5)
    node[right,inner sep=1.5pt] {$(12,27)$};

\node[knowncolor,rotate=35]
    at (5.5,21) {$l=3k$};

\node[knowncolor,align=center]
    at (3.2,31)
    {Known realizable\\intersection forms};

\begin{scope}[shift={(0.2,-3.8)},
    every node/.style={font=\small,anchor=west}]

    \node[realized,anchor=center] at (0,0) {};
    \node at (0.35,0) {Known to be realizable};

    \fill[excludedcolor] (0,-2.6) circle[radius=1.4pt];
    \node at (0.35,-2.6) {Excluded by Furuta--HLSX};

    \draw[knowncolor,thick,dashed]
        (-0.2,-5.2)--(0.2,-5.2);
    \node at (0.35,-5.2) {Conjectured sharp boundary};

    \draw[newcolor,fill=white,thick] (6.2,0) circle[radius=3.1pt];
    \fill[newcolor] (6.2,0) circle[radius=1.6pt];
    \node at (6.55,0) {Excluded by Corollary~\ref{cor:intro-bound}};

    \node[unresolved,anchor=center] at (6.2,-2.6) {};
    \node at (6.55,-2.6) {Remaining unresolved cases};

    \draw[gray!75!black,thick]
        (6,-5.2)--(6.4,-5.2);
    \node at (6.55,-5.2) {Previously established lower bound};

\end{scope}
\end{tikzpicture}

\caption{Geography of smooth simply connected spin four-manifolds
with intersection form $2k(-E_8)\oplus lH$.
Each marked lattice point represents an intersection form.
Squares denote forms on or above $l=3k$, realized by
connected sums of K3 surfaces and $S^2\times S^2$.
Small dots mark forms excluded by Furuta and HLSX, and circled dots
mark the additional exclusions of Corollary~\ref{cor:intro-bound}.
Open circles denote unresolved cases.}
\label{fig:bounds}

\par\vspace{0.5cm}

\begin{minipage}{\linewidth}
\centering
\small
\setlength{\tabcolsep}{9pt}
\renewcommand{\arraystretch}{1.03}
\begin{tabular}{rrrrr}
\toprule
$k$ & $|\sigma|$ & Furuta--HLSX & $L_{\mathrm{ST}}(k)$ & $11/8$\\
\midrule
1  & 16  & 3  & 3           & 3  \\
2  & 32  & 6  & 6           & 6  \\
3  & 48  & 9  & 9           & 9  \\
4  & 64  & 11 & \textbf{12} & 12 \\
5  & 80  & 12 & 12          & 15 \\
6  & 96  & 14 & 14          & 18 \\
7  & 112 & 17 & 17          & 21 \\
8  & 128 & 20 & 20          & 24 \\
12 & 192 & 27 & \textbf{28} & 36 \\
20 & 320 & 43 & \textbf{44} & 60 \\
28 & 448 & 59 & \textbf{60} & 84 \\
\bottomrule
\end{tabular}
\captionof{table}{Selected lower bounds for $l=b^+(X)$. Bold entries
mark the improvements given by Corollary~\ref{cor:intro-bound}.}
\label{tab:spin-bounds}
\end{minipage}
\end{figure}

\subsection{Outline of the proof}

Fix $k\equiv4\pmod8$ and $l=2k+3$. Let $G=\Pin(2)$ and let
$T=S^1$ be its identity component.
Write $\HH$ for the quaternionic representation and $D$ for the
real sign representation of $G/T$. Restricting a Furuta--Mahowald
class $\beta:S^{k\HH}\to S^{lD}$ to $T$ gives, via \eqref{eq:A},
a stable cohomotopy class
\[
 \alpha\in\widetilde\pi_s^{l-1}(\CP^{2k-1}_+).
\]
When $\beta$ arises from the monopole map, the Bauer--Furuta
comparison theorem~\cite[Propositions~3.3--3.4]{BF} gives
\[
 h(\alpha)=\pm\SW_X(\s_0)\,x^{k+1}
 \quad\text{in }H^{2k+2}(\CP^{2k-1};\Z),
\]
where $h$ is the ordinary Hurewicz map and $x=c_1(\mathcal O(1))$.
Since the Hurewicz map is a rational
isomorphism for finite complexes, it suffices to show that $\alpha$
has infinite order.

The principal difficulty is that the circle restriction $\alpha$
may depend on the choice of the normalized Furuta--Mahowald class
$\beta$. We overcome this difficulty by showing that the level $(k,l)$
alone determines the transfer of $\alpha$ to $G$ up to sign.
More precisely, regarding $\alpha$ as a $T$-equivariant stable map
from $S(k\HH)_+$ to $S^{l-1}$, we prove in
Proposition~\ref{prop:transfer} that
\[
 \tr(\alpha)=\pm a_{(l-1)D}\circ c,\qquad
 c:S(k\HH)_+\longrightarrow S^0,
\]
where $c$ collapses the unit sphere to the non-basepoint and
$a_{(l-1)D}$ is the Euler map.

HLSX detect this composite in equivariant real $K$-theory
\cite[Lemma~6.2]{HLSX}. The free action of $T$ on $S(k\HH)$ and
Bott periodicity give
\[
 \widetilde{KO}_T^{2k+2}(S(k\HH)_+)
 \cong KO^{2k+2}(\CP^{2k-1})
 \cong KO^2(\CP^{2k-1}).
\]
This group is torsion-free by Lemma~\ref{lem:KO}. If $\alpha$ were
torsion, its $KO$-Hurewicz image would vanish. Since the $KO$-Hurewicz
map commutes with transfer, the image of $\tr(\alpha)$ would also
vanish. This contradicts the HLSX
calculation and proves Theorem~\ref{thm:intro-nonvanishing}.
Section~\ref{sec:arithmetic} also gives an arithmetic refinement
(Corollary~\ref{cor:cong}).

\subsection{Sharpness of the obstruction}

The transfer argument applies to every normalized class at the
specified levels. We can determine exactly which levels admit a
class satisfying the vanishing required by simple type. For $l>1$,
call a Furuta--Mahowald class
\emph{simple-type-compatible} if its associated class $\alpha$
satisfies $h(\alpha)=0$ whenever $4k-l-1>0$.

\begin{theorem}[Sharpness]\label{thm:intro-sharp}
For $k\geq2$ and $l>1$, a simple-type-compatible Furuta--Mahowald
class of level $(k,l)$ exists if and only if $l\geq L_{\mathrm{ST}}(k)$.
\end{theorem}
\endgroup

Section~\ref{sec:sharp} proves Theorem~\ref{thm:intro-sharp} by constructing
compatible classes at the remaining boundary levels. Whether these
classes arise from smooth spin four-manifolds is a separate question.
For example, at $(k,l)=(5,12)$ the circle restriction lies in
$\widetilde\pi_s^{11}(\CP^9_+)$, whose ordinary Hurewicz image
vanishes because $H^{11}(\CP^9;\Z)=0$. It is therefore natural to ask
whether the torsion in stable cohomotopy imposes further restrictions
on Furuta--Mahowald classes arising from monopole maps.

Section~\ref{sec:bf-simple} gives two conditional bounds.
If $X$ has BF blowup simple type, as conjectured by Kato, Kishimoto,
Nakamura, and Yasui~\cite[Conjecture~1.22(1)]{BFsimple}, then
$l\geq2k+3$ for $k\equiv1\pmod8$ with $k\geq9$.
The case $(5,12)$ illustrates the limits of this obstruction.
Under the separate hypothesis that the Bauer--Furuta invariant of
$\s_0$ vanishes in expected dimensions greater than three, we obtain
$l\geq L(k)+1$ for every $k\geq4$, excluding $(5,12)$ in particular.

\section{Seiberg--Witten invariants}

Throughout this section, let $(X,g)$ be a closed, connected, oriented
Riemannian four-manifold with $b_1(X)=0$ and $b^+(X)>1$.
We recall the conventions for Seiberg--Witten invariants used below.
For the general theory, we refer to Morgan~\cite{Morgan}.

\subsection{The Seiberg--Witten equations}

A $\Spin^c$ structure $\s$ on $X$ is a lift of the oriented
orthonormal frame bundle $P_{\mathrm{SO}(4)}(TX)$ to a
principal $\Spin^c(4)$-bundle $P_{\s}$, where
\[
\Spin^c(4)
=
\frac{\Spin(4)\times U(1)}{\{(1,1),(-1,-1)\}}.
\]
Here the lift is taken with respect to the natural projection
$\Spin^c(4)\to\mathrm{SO}(4)$.
Using the identification
$\Spin(4)\cong SU(2)_+\times SU(2)_-$,
the two complex two-dimensional representations
\[
[g_+,g_-,z]\longmapsto zg_\pm\in U(2)
\]
define the positive and negative spinor bundles
$S^\pm_{\s}$.
Their determinant bundles are canonically isomorphic:
\[
L_{\s}:=\det S^+_{\s}\cong\det S^-_{\s}.
\]
The line bundle $L_{\s}$ is called the determinant line
bundle of $\s$, and we write
$c_1(\s):=c_1(L_{\s})$.
A spin structure induces a distinguished $\Spin^c$ structure
$\s_0$ with trivial determinant line bundle.
In particular, when $X$ is simply connected and spin,
the spin structure is unique. The set of isomorphism classes of $\Spin^c$ structures,
when nonempty, is a torsor for $H^2(X;\Z)$, acting by
tensoring with complex line bundles.

Let $\mathcal A(L_{\s})$ denote the affine space of smooth
unitary connections on $L_{\s}$.
For each $A\in\mathcal A(L_{\s})$, the Levi--Civita connection
of $g$ together with $A$ determines a Dirac operator
\[
D_A^+:\Gamma(S^+_{\s})\longrightarrow\Gamma(S^-_{\s}).
\]
The configuration space of Seiberg--Witten theory is
\[
\mathcal C_{\s}
=
\mathcal A(L_{\s})\times\Gamma(S^+_{\s}).
\]
Given an imaginary-valued self-dual two-form
$\eta\in i\Omega_g^+(X)$, the perturbed Seiberg--Witten
equations for $(A,\psi)\in\mathcal C_{\s}$ are
\[
\begin{cases}
D_A^+\psi=0,\\
F_A^+=q(\psi)+\eta.
\end{cases}
\]
Here $F_A^+$ denotes the self-dual part of the curvature of $A$.
To define the quadratic map $q:S^+_{\s}\to i\Lambda_g^+$, we use
the real vector bundle isomorphism induced by Clifford multiplication
\[
c_+:i\Lambda_g^+\longrightarrow
\operatorname{Herm}_0(S^+_{\s}),
\]
where the target consists of trace-free Hermitian
endomorphisms of the positive spinor bundle.
We define the quadratic map $q$ by
\[
q(\psi)
=
c_+^{-1}\left(
\psi\psi^*-\frac12|\psi|^2
\operatorname{Id}_{S^+_{\s}}
\right).
\]
The gauge group $\mathcal G=C^\infty(X,S^1)$
acts on $\mathcal C_{\s}$ by
\[
v\cdot(A,\psi)
=
(A-2v^{-1}dv,v\psi).
\]
The factor $2$ is due to the fact that the central $U(1)$
subgroup of $\Spin^c(4)$ acts on spinors with weight one
and so on the determinant line with weight two.
The Seiberg--Witten equations are invariant under this
gauge action.
See~\cite{Witten,Morgan}.

Let
\[
\mathcal Z_{\s}(g,\eta)
=
\left\{
(A,\psi)\in\mathcal C_{\s}:
D_A^+\psi=0,\quad F_A^+=q(\psi)+\eta
\right\}
\]
be the solution space of the perturbed Seiberg--Witten
equations. The Seiberg--Witten moduli space is the quotient
\[
\mathcal M_{\s}(g,\eta)
=
\mathcal Z_{\s}(g,\eta)/\mathcal G.
\]
A solution is called reducible if $\psi\equiv0$ and
irreducible otherwise. The gauge action is free on the
irreducible configuration space.

To describe the Coulomb slice, fix a basepoint $p\in X$ and let
$\mathcal G_p=\{v\in\mathcal G:v(p)=1\}$ be the based gauge group.
Evaluation at $p$ gives the exact sequence
\[
1\longrightarrow\mathcal G_p
\longrightarrow\mathcal G
\xrightarrow{\;\operatorname{ev}_p\;}
S^1\longrightarrow1.
\]
Fix a reference connection $A_0$ on $L_{\s}$ and write any other
unitary connection as $A=A_0+a$ with $a\in i\Omega^1(X)$.
Since $b_1(X)=0$, we have $H^1(X;\Z)=0$. Thus every gauge transformation can be
written as $v=e^{if}$ for a smooth real-valued function
$f$. Its action on the connection variable is
\[
a\longmapsto a-2i\,df.
\]
Writing $a=i\alpha$, we can impose the gauge-fixing
condition
\[
d^*(a-2i\,df)=0
\]
by solving the Poisson equation
\[
\Delta f=\frac12d^*\alpha,
\qquad \Delta=d^*d.
\]
The right-hand side has integral zero, so a solution
exists and is unique up to an additive constant.
By requiring $f(p)=0$ at the chosen basepoint, we obtain
a unique based gauge transformation bringing the
configuration into the Coulomb slice
\[
\mathcal C_{\s}^{\mathrm{Coul}}
=
\left\{
(A_0+a,\psi):
d^*a=0
\right\}.
\]
The condition $d^*a=0$ expresses the $L^2$-orthogonality
of the connection variable to the infinitesimal gauge
directions. Each $\mathcal G_p$-orbit meets the Coulomb slice
in exactly one point. The residual group $\mathcal G/\mathcal G_p\cong S^1$
acts by constant phase multiplication,
\[
z\cdot(a,\psi)=(a,z\psi).
\]

If $X$ is spin, the determinant line bundle of the spin-induced
structure $\s_0$ is trivial, and we may choose $A_0$ to be
flat. The unperturbed monopole map in Coulomb gauge is
therefore
\[
\begin{aligned}
\mu:\ker d^*\oplus\Gamma(S^+_{\s_0})
&\longrightarrow
i\Omega^+(X)\oplus\Gamma(S^-_{\s_0}),\\
(a,\psi)&\longmapsto
\bigl(d^+a-q(\psi),D^+_{A_0+a}\psi\bigr),
\end{aligned}
\]
where $\ker d^*$ is taken in $i\Omega^1(X)$.
The unperturbed moduli space is $\mathcal M_{\s_0}(g,0)=\mu^{-1}(0)/S^1$.

\subsection{The Seiberg--Witten invariant}

We return to an arbitrary $\Spin^c$ structure $\s$ on $X$.
The compactness theorem of Seiberg--Witten theory asserts that
$\mathcal M_{\s}(g,\eta)$ is compact. Since $b^+(X)>1$,
a generic choice of the perturbation $\eta$
eliminates reducible solutions and makes the moduli space a smooth compact
manifold, possibly empty, of dimension equal to the
Fredholm index of the gauge-fixed deformation complex.
By the Atiyah--Singer index theorem, this dimension is
\begin{equation}\label{eq:dim}
\begin{aligned}
d_X(\s)
&=
2\ind_{\C}D_A^+
-\bigl(1-b_1(X)+b^+(X)\bigr)\\
&=
\frac{c_1(\s)^2-2\chi(X)-3\sigma(X)}4.
\end{aligned}
\end{equation}
In particular, for a generic perturbation the moduli
space is empty if $d_X(\s)<0$.
A homology orientation, namely an orientation of
$H^1(X;\R)\oplus H^+(X;\R)$, induces an orientation
of the regular moduli space.
For $b^+(X)>1$, different generic choices of metric
and perturbation give oriented cobordant moduli spaces.
We refer to Morgan~\cite{Morgan} for the analytical
foundations of these statements.
When the metric and perturbation are understood, we
abbreviate the moduli space to $\mathcal M_{\s}$.

Using the based gauge group $\mathcal G_p$, we form the based moduli
space $\widetilde{\mathcal M}_{\s}=\mathcal Z_{\s}(g,\eta)/\mathcal G_p$.
For a generic perturbation, all solutions are irreducible, so the
residual circle $S^1$ acts freely on $\widetilde{\mathcal M}_{\s}$.
The quotient projection defines a principal $S^1$-bundle
\[
S^1\longrightarrow
\widetilde{\mathcal M}_{\s}
\xrightarrow{\;\pi\;}
\mathcal M_{\s}.
\]
Let $\mathcal L=\widetilde{\mathcal M}_{\s}\times_{S^1}\C$ be the associated
complex line bundle and put $u=c_1(\mathcal L)\in H^2(\mathcal M_{\s};\Z)$.
When $d_X(\s)=2m$ with $m\geq0$, define the Seiberg--Witten invariant by
\[
\SW_X(\s)
:=
\left\langle u^m,[\mathcal M_{\s}]\right\rangle.
\]
For $m=0$, this is the signed count of monopoles.
In negative or odd virtual dimension, the
invariant is defined to be zero.
For $b^+(X)>1$, the resulting integer is independent
of the metric and generic perturbation, once a homology
orientation has been fixed~\cite{Morgan,BF}.

\subsection{Simple type}

We say that $X$ has \emph{Seiberg--Witten simple type} if
$\SW_X(\s)$ vanishes for every $\Spin^c$ structure $\s$ of positive
expected dimension. He, Li, and Wang proved the following theorem
without any restriction on $b_1(X)$.

\begin{theorem}[He--Li--Wang {\cite[Corollary~1.3]{HLW}}]\label{thm:st}
Let $X$ be a closed, connected, oriented smooth four-manifold with
$b^+(X)>1$. Then $X$ has Seiberg--Witten simple type.
For every $\Spin^c$ structure $\s$ on $X$,
\[
 \SW_X(\s)\ne0\quad\Longrightarrow\quad d_X(\s)=0.
\]
\end{theorem}

The notation $d_X(\s)$ in \eqref{eq:dim} refers to the expected
dimension for a given $\Spin^c$ structure on $X$. For the spin-induced
structure $\s_0$ on a manifold with $b_1(X)=0$ and intersection form
\eqref{eq:form}, this dimension depends only on $(k,l)$. We write
\begin{equation}\label{eq:spindim}
 d(k,l):=4k-l-1=d_X(\s_0).
\end{equation}

\section{Equivariant stable homotopy theory}
In this section we give the definitions used in the argument, emphasizing the distinction between ordinary and refined invariants.

\subsection{Representations, stable maps and Euler maps}
Set $T=S^1\subset\C$ and $G=\Pin(2)=T\cup jT\subset\HH^\times$, where $\HH$ is the algebra of quaternions, and $jzj^{-1}=\bar z$. Write $D$ for the real sign representation (trivial on $T$, with $j$ acting by $-1$), and $\HH$ for the real four-dimensional quaternionic representation with left multiplication. On restriction to $T$, $\HH\cong\C\oplus\C$ as a complex representation using coordinates $z_1+z_2j$. The notation $mV$ denotes a direct sum of $m$ copies of $V$.

For a real orthogonal representation $V$, let $S(V)$ denote its unit sphere and $S^V$ its one-point compactification based at infinity. The Euler map $a_V:S^0\to S^V$ sends the non-basepoint to $0$. It satisfies $a_{V+W}=a_V\wedge a_W$ under $S^{V+W}\cong S^V\wedge S^W$. For an unbased space $A$, we use $A_+$ to denote $A$ with a disjoint basepoint. There is a cofiber sequence
\begin{equation}\label{eq:cofiber}
 S(V)_+\xrightarrow{c}S^0\xrightarrow{a_V}S^V\xrightarrow{\partial}\Sigma S(V)_+,
\end{equation}
where $c$ collapses the unit sphere to the non-basepoint.

\begin{definition}[Equivariant stable cohomotopy]
For based finite $G$-CW complexes $A,B$, use
\[
 [A,B]^G_{\mathcal U}=\underset{V\subset\mathcal U}{\operatorname{colim}}
 [S^V\wedge A,S^V\wedge B]^G_*,\qquad
 \mathcal U=\bigoplus_{n\geq1}(\R\oplus D\oplus\HH).
\]
In other words, suppose \(V\subset W\subset\mathcal U\) are finite-dimensional \(G\)-representations. Since the representations are orthogonal, we can write
\[
W=V\oplus V^\perp_W.
\]
Put \(E=V^\perp_W\). We have the natural identification
\[
S^W\cong S^E\wedge S^V.
\]
The transition map is defined as
\[
\begin{aligned}
t_{V,W}:[S^V\wedge A,S^V\wedge B]^G_*
&\longrightarrow [S^W\wedge A,S^W\wedge B]^G_*,\\
[f]&\longmapsto[\operatorname{id}_{S^E}\wedge f].
\end{aligned}
\]
Thus each transition map suspends by $E$, and the stable classes
form the colimit of this system.
The universe $\mathcal U$ is the chosen supply of allowed representations. We omit its subscript, and use its restriction for $T$-equivariant groups.
\end{definition}

The representations $D$ and $\HH$ are the types
occurring in the finite-dimensional approximation of the
spin monopole map. We also include infinitely many copies
of the trivial representation $\R$, so that ordinary
suspension gives the stable homotopy classes an abelian
group structure.

Our universe $\mathcal U$ is not complete: a complete
$G$-universe contains infinitely many copies of every
irreducible real representation of $G$. Enlarging
$\mathcal U$ to a complete universe preserves the
Euler-class identity
\[
\beta a_{k\HH}=a_{lD}.
\]
Hence nonexistence of a Furuta--Mahowald class in the
complete universe implies its nonexistence in $\mathcal U$.

Conversely, the destabilization results discussed in
\cite[Remark~1.18]{HLSX} imply that the existence of a
Furuta--Mahowald class is independent of the choice of
universe. We use this converse only when establishing
the sharpness of our abstract stable homotopy obstruction,
and not in deriving the nonexistence results.

\subsection{Bauer--Furuta and Furuta--Mahowald classes}
Numbered references to Bauer--Furuta~\cite{BF} and Bauer~\cite{BauerII}
follow the arXiv versions listed in the bibliography.

Fix an integer $r\geq 4$ and write $L^2_r=W^{r,2}$
for the Sobolev completion of the corresponding space of
smooth sections. The monopole map extends to a smooth map
\[
\mu:\mathcal E_r\longrightarrow\mathcal F_{r-1},
\]
where
\[
\begin{aligned}
\mathcal E_r
&=
\ker\left(
d^*:L^2_r(iT^*X)\longrightarrow L^2_{r-1}(i\R)
\right)
\oplus L^2_r(S^+_{\s_0}),\\
\mathcal F_{r-1}
&=
L^2_{r-1}(i\Lambda^+T^*X)
\oplus L^2_{r-1}(S^-_{\s_0}).
\end{aligned}
\]
Relative to the flat determinant connection $A_0$,
we decompose $\mu=L+K$, where
\[
L(a,\psi)=(d^+a,D^+_{A_0}\psi)
\]
is a linear Fredholm operator due to the ellipticity of the Dirac
operator and the operator $d^*\oplus d^+$, and
\[
K(a,\psi)=
\left(-q(\psi),\frac12 c(a)\psi\right)
\]
is the nonlinear term, with $c$ denoting Clifford
multiplication.
Since $r>2=\frac12\dim X$, Sobolev multiplication
implies that $K$ maps bounded subsets of $\mathcal E_r$
to bounded subsets of $L^2_r(i\Lambda^+T^*X\oplus S^-_{\s_0})$.
The compactness of the inclusion $L^2_r\hookrightarrow L^2_{r-1}$
then implies that $K:\mathcal E_r\to\mathcal F_{r-1}$
is a compact nonlinear map.

The spin structure underlying $\s_0$ equips each of
the complex rank-two spinor bundles $S^\pm_{\s_0}$
with a parallel quaternionic structure
\[
J^\pm:S^\pm_{\s_0}\longrightarrow S^\pm_{\s_0},
\qquad
(J^\pm)^2=-1,
\qquad
J^\pm(z\psi)=\bar z J^\pm\psi.
\]
These structures extend the $T$-gauge action
to an action of $G$.
More precisely, $G$ acts trivially on the base $X$,
and its action on the bundles is determined by
\[
\begin{aligned}
z\cdot(a,\psi)&=(a,z\psi),&
j\cdot(a,\psi)&=(-a,J^+\psi),\\
z\cdot(\omega,\chi)&=(\omega,z\chi),&
j\cdot(\omega,\chi)&=(-\omega,J^-\chi),
\end{aligned}
\qquad z\in T.
\]
Thus, as real $G$-representations, each fiber of
$iT^*X$ is isomorphic to $D^{\oplus 4}$,
each fiber of $i\Lambda^+T^*X$ is isomorphic to
$D^{\oplus 3}$, and each fiber of $S^\pm_{\s_0}$
is isomorphic to the standard quaternionic
representation $\HH$.
The identities
\[
q(J^+\psi)=-q(\psi),\qquad
D^+_{A_0-a}J^+=J^-D^+_{A_0+a}
\]
imply that the monopole map is $G$-equivariant.
Both its linear part $L$ and its nonlinear part $K$
are $G$-equivariant.

To construct a finite-dimensional approximation of $\mu$,
let $L^*$ denote the formal $L^2$-adjoint of $L$ and
consider the nonnegative self-adjoint elliptic operator
$LL^*$ on the target space. With respect to the decomposition
into self-dual forms and negative spinors, we have
\[
LL^*=
\begin{pmatrix}
d^+(d^+)^* & 0\\
0 & D^+_{A_0}D^-_{A_0}
\end{pmatrix},
\]
where $D^-_{A_0}=(D^+_{A_0})^*$.
Since $L$ is $G$-equivariant, so is $LL^*$.
Its eigenspaces are therefore finite-dimensional
$G$-representations.

For a spectral cutoff $\lambda>0$, define
\[
F_\lambda=
\bigoplus_{0\leq\nu\leq\lambda}
\ker(LL^*-\nu I),
\qquad
E_\lambda=L^{-1}(F_\lambda).
\]
Equivalently, the source space is given by
\[
E_\lambda=
\bigoplus_{0\leq\nu\leq\lambda}
\ker(L^*L-\nu I).
\]
For each positive eigenvalue $\nu$, the linear operator
$L$ induces a $G$-equivariant isomorphism
\[
L:\ker(L^*L-\nu I)
\xrightarrow{\;\cong\;}
\ker(LL^*-\nu I).
\]
In particular, both $E_\lambda$ and $F_\lambda$
are finite-dimensional $G$-representations.

Let $P_\lambda$ be the $L^2$-orthogonal projection
onto $F_\lambda$. The finite-dimensional approximation
of the monopole map is defined by
\[
\mu_\lambda:E_\lambda\longrightarrow F_\lambda,
\qquad
\mu_\lambda(x)=Lx+P_\lambda K(x).
\]
The projections $P_\lambda$ converge strongly to the
identity in the target Sobolev space. Since $K$ is compact,
$P_\lambda K$ converges to $K$ uniformly on bounded
subsets of $\mathcal E_r$.

The a priori estimates for the monopole map imply that
the inverse image of any bounded subset of
$\mathcal F_{r-1}$ is bounded in $\mathcal E_r$.
Consequently, given $\varepsilon>0$, one may choose
$R$ sufficiently large such that
\[
\|\mu(x)\|_{L^2_{r-1}}>2\varepsilon
\qquad\text{whenever}\qquad
\|x\|_{L^2_r}=R.
\]
Since $P_\lambda K$ converges uniformly to $K$ on the ball of
radius $R$, for all sufficiently large $\lambda$ we have
\[
\|\mu_\lambda(x)\|_{L^2_{r-1}}>\varepsilon
\qquad\text{for }x\in\partial B_R(E_\lambda).
\]
Collapsing the complement of the open
$\varepsilon$-ball in $F_\lambda$ to the basepoint
therefore gives a based $G$-equivariant map
\[
\widehat\mu_\lambda:
\frac{B_R(E_\lambda)}{\partial B_R(E_\lambda)}
\longrightarrow
\frac{B_\varepsilon(F_\lambda)}
{\partial B_\varepsilon(F_\lambda)}.
\]
Identifying these quotients with representation spheres,
we obtain
\[
\widehat\mu_\lambda:
S^{E_\lambda}\longrightarrow S^{F_\lambda}.
\]

If $\lambda'>\lambda$ are two sufficiently large
spectral cutoffs, we have $G$-equivariant decompositions
\[
E_{\lambda'}=E_\lambda\oplus V,\qquad
F_{\lambda'}=F_\lambda\oplus W,
\]
where $L|_V:V\to W$ is an isomorphism.
The compactness of the nonlinear term allows one to
deform the larger finite-dimensional approximation
to the split map
\[
(x,v)\longmapsto
\bigl(\mu_\lambda(x),L|_V(v)\bigr)
\]
without introducing zeros on the boundary of the
chosen ball. After identifying $W$ with $V$ via $L$,
this gives a based equivariant homotopy
\[
\widehat\mu_{\lambda'}
\simeq_G
\widehat\mu_\lambda\wedge\operatorname{id}_{S^V}.
\]
Thus increasing the spectral cutoff corresponds precisely
to suspension by additional $G$-representations.

The resulting stable equivariant homotopy class is
independent of the sufficiently large spectral cutoff
and, after cancelling the common representation summands,
defines an element
\[
\operatorname{BF}_G(X,\s_0)
\in
[S^{\ker L},S^{\operatorname{coker}L}]^G_{\mathcal U}.
\]
This is the $G$-equivariant Bauer--Furuta
refinement of the Seiberg--Witten invariant
\cite{BF,Furuta,HLSX}.

For $b_1(X)=0$, the complex Dirac index is $-\sigma(X)/8=2k$ by the index theorem.
Consider first the differential-form component of the
linearized operator,
\[
d^+:\ker d^*\subset L^2_r(iT^*X)
\longrightarrow L^2_{r-1}(i\Lambda^+T^*X).
\]
If $a\in\ker d^*$ satisfies $d^+a=0$, then $da$ is
anti-self-dual. Since $da$ is exact, Stokes' theorem
implies
\[
0=\int_X da\wedge da=\|da\|_{L^2}^2,
\]
where we have used that $a$ is imaginary-valued.
Consequently, $da=0$, so $a$ is harmonic.
Thus
\[
\ker(d^+|_{\ker d^*})
\cong H^1(X;i\R)=0.
\]
On the other hand, the cokernel is naturally identified
with the space of harmonic self-dual two-forms,
\[
\operatorname{coker}(d^+|_{\ker d^*})
\cong
\ker(d^+)^*
=
\mathcal H^+(X;i\R).
\]
Indeed, $(d^+)^*\omega=d^*\omega$ for a self-dual
two-form $\omega$, and the self-duality condition
implies that $d^*\omega=0$ if and only if $d\omega=0$.
Since $T$ acts trivially on differential forms while
$j$ acts by multiplication by $-1$, this cokernel is
isomorphic to the direct sum of $l=b^+(X)$ copies
of the sign representation $D$. Hence
\[
\operatorname{ind}_G(d^+|_{\ker d^*})=-lD.
\]

Combining this with the quaternionic Dirac index,
we obtain the equivariant Fredholm index
\[
\operatorname{ind}_G(L)
=
k\HH-lD
\qquad\text{in }RO(G).
\]
For a sufficiently large spectral cutoff $\lambda$,
the finite-dimensional source and target representations
therefore admit decompositions
\[
E_\lambda\cong k\HH\oplus V_\lambda,
\qquad
F_\lambda\cong lD\oplus V_\lambda,
\]
where $V_\lambda$ is a finite-dimensional subrepresentation
of the universe $\mathcal U$. In these coordinates, the
finite-dimensional approximation gives a based $G$-equivariant map
\[
\widehat\mu_\lambda:
S^{k\HH\oplus V_\lambda}
\longrightarrow
S^{lD\oplus V_\lambda}.
\]
By the definition of equivariant stable cohomotopy,
this map represents a class
\[
\beta=\operatorname{BF}_G(X,\s_0)
\in[S^{k\HH},S^{lD}]^G_{\mathcal U}.
\]
In this sense, the common representation $V_\lambda$
is cancelled by stabilization. This does not require
$\widehat\mu_\lambda$ to be the suspension of an
actual map $S^{k\HH}\to S^{lD}$.

An additional property of the monopole map is that
its restriction to the $T$-fixed subspace is linear.
Indeed, since $T$ acts by scalar multiplication on
spinors, its fixed subspace consists precisely of
configurations with vanishing spinor. On this
subspace,
\[
\mu(a,0)=(d^+a,0).
\]
Writing $V_\lambda\cong mD\oplus n\HH$, the
restriction of the finite-dimensional approximation
to the $T$-fixed representation spheres is therefore,
up to equivariant homotopy and the chosen linear
identifications, the standard inclusion
\[
\widehat\mu_\lambda^T:
S^{mD}\longrightarrow S^{(m+l)D}
\]
induced by
\[
mD\longrightarrow mD\oplus lD,
\qquad a\longmapsto(a,0).
\]
After stabilization, its $T$-geometric fixed-point
map is the Euler map
\[
a_{lD}:S^0\longrightarrow S^{lD},
\]
regarded as a $G/T$-equivariant map.
The equivariant Hopf theorem then gives the
normalization identity
\[
\beta\circ a_{k\HH}=a_{lD}
\qquad\text{in }[S^0,S^{lD}]^G_{\mathcal U}.
\]
This is the normalization property of the
Bauer--Furuta class established by Furuta;
see~\cite[Theorem~1.14 and its proof]{HLSX}.

\begin{definition}[Furuta--Mahowald class]
A level-$(k,l)$ class is a stable map
\begin{equation}\label{eq:norm}
 \beta\in[S^{k\HH},S^{lD}]^G,\qquad \beta\,a_{k\HH}=a_{lD}.
\end{equation}
The second equality is the normalization. Every actual spin monopole map gives such a class, but an abstract normalized class need not be realized by a smooth four-manifold.
\end{definition}
HLSX compute the existence of these classes by studying equivariant Mahowald invariants, i.e. the possible factorizations of representation Euler maps through other representation Euler maps. In particular, their result says that \eqref{eq:norm} exists exactly when $l\geq L(k)$ for $k\geq2$.

\subsection{Circle restriction and the Hurewicz homomorphism}
Restriction $\res$ forgets the action of $j$ but retains the gauge circle. Suppose $l>1$. In the restricted universe $[S^0,S^m]^T=0$ for every $m>0$. Indeed, at a finite suspension stage $V=\R^a\oplus\C^b$, the sphere $S^V$ has fixed sphere $S^a$ and free cells outside it, all of equivariant cell dimension at most $\dim_\R V$. A map to $S^{V+\R^m}$ is null on the fixed sphere by connectivity; the nullhomotopy extends over the free cells by the connectivity of the target. Passing to stable classes gives the vanishing.

Consequently \eqref{eq:cofiber} yields an isomorphism by the connecting map, and the free circle quotient yields the next identification:
\begin{equation}\label{eq:A}
 A_{k,l}:=[S^{k\HH},S^{lD}]^T
 \cong [S(k\HH)_+,S^{l-1}]^T
 \cong \widetilde\pi_s^{l-1}(\CP^{2k-1}_+).
\end{equation}
Here $S(k\HH)/T=\CP^{2k-1}$. Let
\[
\partial_{k\HH}:S^{k\HH}\longrightarrow\Sigma S(k\HH)_+
\quad\text{and}\quad
q:S(k\HH)_+\longrightarrow\CP^{2k-1}_+
\]
be the cofiber connecting map and the quotient by $T$, respectively.
The quotient identification in stable cohomotopy with trivial target follows from the free-cell adjunction and cellular induction (Bauer--Furuta~\cite[Proposition~3.4]{BF}). We write $\CP^n_+$ for $\CP^n$ with a disjoint basepoint and use it in reduced stable cohomotopy. The disjoint basepoint contributes nothing in positive stable cohomotopy degrees. Define $\alpha$ by the composition
\[
\res\beta\in[S^{k\HH},S^l]^T
\xmapsto{\,(\partial_{k\HH}^*)^{-1}\,}
[\Sigma S(k\HH)_+,S^l]^T
\xmapsto{\,\Sigma^{-1}\,}
[S(k\HH)_+,S^{l-1}]^T
\xmapsto{\,(q^*)^{-1}\,}
\widetilde\pi_s^{l-1}(\CP^{2k-1}_+),
\]
where $q^*$ is pullback along the quotient map.

The Hurewicz map in this setting is
\[
h:\widetilde\pi_s^{l-1}(\CP^{2k-1}_+)
\longrightarrow
\widetilde H^{l-1}(\CP^{2k-1}_+;\Z)
\cong H^{l-1}(\CP^{2k-1};\Z).
\]
It is induced by the unit map of spectra $\mathbb S\to H\Z$. Equivalently it pulls back the sphere's fundamental cohomology class along a stable representative and desuspends. For $l$ odd, put $x=c_1(\mathcal O(1))$ and $h(\alpha)=n x^{(l-1)/2}$. Bauer--Furuta's comparison theorem~\cite[Propositions~3.3--3.4]{BF} identifies $n$, up to the overall orientation convention, with the ordinary Seiberg--Witten invariant when $d(k,l)\geq0$ is even:
\begin{equation}\label{eq:compare}
 n=\pm\SW_{X}(\s_0).
\end{equation}
The pairing uses $\int_{\CP^{2k-1}}x^{2k-1}=1$. Since stable cohomotopy of a finite complex is finitely generated and the Hurewicz map is a rational isomorphism, $h(\alpha)=0$ is equivalent to $\alpha$ being torsion. If $l$ is even, the Hurewicz image is automatically zero because projective space has only even-dimensional cohomology. Thus simple type restricts the rational part, but generally not the torsion part, of the Bauer--Furuta invariant.

\subsection{Restriction, transfer and equivariant $KO$}
Let $P=G/T$ be the two-point $G$-set. The cofiber sequence of the sign representation is
\begin{equation}\label{eq:Dcofiber}
 P_+\longrightarrow S^0\xrightarrow{a_D}S^D\longrightarrow\Sigma P_+.
\end{equation}
For a based $G$-space or spectrum $Y$ and target $B$, the orbit adjunction identifies $[P_+\wedge Y,B]^G$ with $[Y,B]^T$. Because the subgroup has finite index, induction and coinduction agree in the stable category; equivalently $P_+$ is self-dual. The transfer $\tr:[Y,B]^T\to[Y,B]^G$ can be constructed by embedding $P$ as $\{+1,-1\}$ in $D$, collapsing the complement of small invariant neighborhoods, and desuspending the resulting map $S^D\to P_+\wedge S^D$. Compose this stable collapse with the adjoint map on $P_+\wedge Y$. This construction is valid in $\mathcal U$ and gives
\begin{equation}\label{eq:mackey}
 \res\tr(z)=z+jz,\qquad \tr(z)\,v=\tr(z\,\res v)
\end{equation}
for any composable stable $G$-map $v$. Here $jz$ means conjugation on domain and target, including suspensions. For a target of the form $S^B$ with $B$ a $G$-representation, the transfer also has the description: take the induction--coinduction adjoint of $z$, a map $Y\to P_+\wedge S^B$, then compose with the fold $P_+\wedge S^B\to S^B$.

Real $K$-theory $KO^0(Y)$ is the Grothendieck group of real vector bundles on a compact space $Y$; its other degrees are defined by suspension and real Bott periodicity. Equivariant $KO_G$ uses equivariant bundles and is represented by a genuine equivariant spectrum; the unit from the sphere spectrum induces the $KO$-Hurewicz map on stable maps. For a representation $B$ we use $\widetilde{KO}_G^B(Y)=\widetilde{KO}_G^0(S^{-B}\wedge Y)$ for based spectra, with the reduced convention understood. The $KO$ Euler class of $B$ is the image of $a_B$ under the unit. All of these constructions commute with finite-index transfers. On a free $T$-space $Z$, $\widetilde{KO}_T^q(Z_+)\cong KO^q(Z/T)$ for integer $q$, by descent of equivariant bundles and suspension. These facts allow the use of ordinary $KO$ groups on projective space to constrain a $G$-equivariant obstruction.

\section{Nonvanishing of Seiberg--Witten invariants at the
Furuta--Mahowald boundary}
\label{sec:general}

Recall that for $k\equiv4\pmod8$, the theorem of
Hopkins--Lin--Shi--Xu gives the lower bound $l\geq 2k+3$.
Moreover, an abstract normalized Furuta--Mahowald class
exists at the boundary level $(k,2k+3)$.
We show that every normalized class at this level has
nonzero ordinary Hurewicz image after restriction to $T$.
Consequently, if such a class arises from the monopole map
of a smooth spin four-manifold, its spin-induced
Seiberg--Witten invariant must be nonzero.

The main ingredient is a transfer identity relating the
circle restriction of a normalized Furuta--Mahowald class
to an equivariant Euler class. The latter can be detected
by equivariant real $K$-theory using the calculations of
Hopkins--Lin--Shi--Xu.

\subsection{The transfer identity}

\begin{proposition}[Transfer identity]
\label{prop:transfer}
Let
\[
\beta\in[S^{k\HH},S^{lD}]^G_{\mathcal U}
\]
be a normalized Furuta--Mahowald class with $l>1$.
Put $P=G/T$ and let $c:S(k\HH)_+\to S^0$ collapse the unit sphere
to the non-basepoint. Under \eqref{eq:A}, let
$\alpha\in[S(k\HH)_+,S^{l-1}]^T$ correspond to $\res\beta$. Then
\begin{equation}
\label{eq:transfer}
\tr(\alpha)=\pm a_{(l-1)D}c
\qquad\text{in }[S(k\HH)_+,S^{(l-1)D}]^G.
\end{equation}
Here the sign depends only on the convention for the
connecting maps in the cofiber sequences.
\end{proposition}

\begin{proof}
We may pass to a complete universe, since the normalization
condition is preserved by the change-of-universe map.
The circle-side identification \eqref{eq:A} is unchanged:
indeed, $S(k\HH)_+$ is a free $T$-space away from its basepoint,
and stable maps from its free cells into an integer-graded
sphere are independent of the choice of universe.

The unit sphere and one-point compactification of $k\HH$
fit into the cofiber sequence
\[
S(k\HH)_+\xrightarrow{c}S^0
\xrightarrow{a_{k\HH}}S^{k\HH}
\xrightarrow{\partial_{k\HH}}\Sigma S(k\HH)_+.
\]
Similarly, since $S(D)=P$, the representation $D$ gives
the cofiber sequence
\[
P_+\longrightarrow S^0
\xrightarrow{a_D}S^D
\longrightarrow\Sigma P_+.
\]
Smashing the latter sequence with $S^{(l-1)D}$ gives
\[
P_+\wedge S^{(l-1)D}
\xrightarrow{\mathrm{fold}}S^{(l-1)D}
\xrightarrow{a_D\cdot}S^{lD}
\xrightarrow{\partial_D}
\Sigma(P_+\wedge S^{(l-1)D}).
\]
Here $\mathrm{fold}$ is induced by the equivariant map
$P_+\to S^0$ sending both non-basepoints to the
non-basepoint.

By definition, the normalization of $\beta$ means that
\[
\beta a_{k\HH}=a_{lD}=a_Da_{(l-1)D}.
\]
Thus we have the commuting square in the middle of the
following diagram of cofiber sequences:
\[
\begin{tikzcd}[column sep=small,row sep=large]
S(k\HH)_+
\arrow[r,"c"]
\arrow[d,dashed,"f"]
&
S^0
\arrow[r,"a_{k\HH}"]
\arrow[d,"a_{(l-1)D}"]
&
S^{k\HH}
\arrow[r,"\partial_{k\HH}"]
\arrow[d,"\beta"]
&
\Sigma S(k\HH)_+
\arrow[d,dashed,"\Sigma f"]
\\
P_+\wedge S^{(l-1)D}
\arrow[r,"\mathrm{fold}"]
&
S^{(l-1)D}
\arrow[r,"a_D\cdot"]
&
S^{lD}
\arrow[r,"\partial_D"]
&
\Sigma(P_+\wedge S^{(l-1)D}).
\end{tikzcd}
\]
Rotating the two distinguished triangles and applying the
morphism-of-triangles axiom gives a stable equivariant
map
\[
f:S(k\HH)_+\longrightarrow P_+\wedge S^{(l-1)D}
\]
making the entire diagram commute.

We next restrict the diagram to the subgroup $T$.
Since $T$ acts trivially on $D$ and on the two cosets
of $P=G/T$, the bottom cofiber sequence becomes
\[
S^{l-1}\vee S^{l-1}
\xrightarrow{\nabla}S^{l-1}
\longrightarrow S^l
\xrightarrow{\partial_D}
S^l\vee S^l,
\]
where $\nabla$ is the ordinary fold map.
The two components of the connecting map $\partial_D$
have degrees $+1$ and $-1$, respectively.

Let $f_+:S(k\HH)_+\to S^{l-1}$ be the component of $\res f$
corresponding to the identity coset $T\in G/T$. Projecting the
rightmost square onto this component gives
\[
(\Sigma f_+)\partial_{k\HH}=\pm\res\beta.
\]

The long exact sequence associated with the upper
cofiber sequence contains
\[
[S^1,S^l]^T
\longrightarrow [\Sigma S(k\HH)_+,S^l]^T
\xrightarrow{\partial_{k\HH}^*}
[S^{k\HH},S^l]^T
\longrightarrow [S^0,S^l]^T.
\]
Because $l>1$, the two outer groups vanish. Consequently,
\[
[\Sigma S(k\HH)_+,S^l]^T
\xrightarrow{\;\cong\;}
[S^{k\HH},S^l]^T.
\]
It follows that $f_+=\pm\alpha$ under the suspension
isomorphism
\[
[S(k\HH)_+,S^{l-1}]^T\cong[\Sigma S(k\HH)_+,S^l]^T.
\]

Since $T$ has finite index in $G$, induction and
coinduction agree in the stable category.
In particular, the adjunction identifies
\[
[S(k\HH)_+,P_+\wedge S^{(l-1)D}]^G
\cong [S(k\HH)_+,S^{l-1}]^T,
\]
and sends $f$ to $f_+$.
By the definition of the finite-index transfer,
\[
\mathrm{fold}\circ f=\tr(f_+).
\]
On the other hand, the left square of the diagram gives
\[
\mathrm{fold}\circ f=a_{(l-1)D}c.
\]
Combining these identities proves
\[
\tr(\alpha)=\pm a_{(l-1)D}c.
\]
\end{proof}

\begin{corollary}[Generalized-cohomology detection]
\label{cor:detect}
Suppose that an equivariant generalized cohomology theory
$E$, equipped with a unit map
$\mathbb S\to E$ and finite-index transfers, satisfies
\[
(a_{(l-1)D}c)^*(1)\neq0
\qquad\text{in }\widetilde E_G^{(l-1)D}(S(k\HH)_+).
\]
If $\widetilde E_T^{l-1}(S(k\HH)_+)$ is torsion-free, then the circle
restriction of every normalized Furuta--Mahowald class
at level $(k,l)$ has infinite order.
\end{corollary}

\begin{proof}
The unit map $\mathbb S\to E$ induces generalized
Hurewicz homomorphisms
\[
h_E^T:[S(k\HH)_+,S^{l-1}]^T\longrightarrow \widetilde E_T^{l-1}(S(k\HH)_+)
\]
and
\[
h_E^G:[S(k\HH)_+,S^{(l-1)D}]^G\longrightarrow \widetilde E_G^{(l-1)D}(S(k\HH)_+).
\]
Naturality of the transfer gives the commutative diagram
\[
\begin{tikzcd}
{[S(k\HH)_+,S^{l-1}]^T}
\arrow[r,"\tr"]
 \arrow[d,"h_E^T"]
 &
 {[S(k\HH)_+,S^{(l-1)D}]^G}
\arrow[d,"h_E^G"]
\\
\widetilde E_T^{l-1}(S(k\HH)_+)
\arrow[r,"\tr_E"]
&
\widetilde E_G^{(l-1)D}(S(k\HH)_+).
\end{tikzcd}
\]
If $\alpha$ were torsion, then $h_E^T(\alpha)=0$
because its target group is torsion-free.
Proposition~\ref{prop:transfer} would therefore imply
\[
\begin{aligned}
0
&=\tr_E(h_E^T(\alpha))\\
&=h_E^G(\tr(\alpha))\\
&=\pm h_E^G(a_{(l-1)D}c)\\
&=\pm(a_{(l-1)D}c)^*(1),
\end{aligned}
\]
contrary to the assumed nonvanishing.
\end{proof}

\subsection{Detection by real $K$-theory}

We now specialize the preceding argument to equivariant
real $K$-theory. Two ingredients are needed: the
torsion-freeness of the relevant nonequivariant $KO$-group
and the nonvanishing of the equivariant Euler class.

By Bott periodicity, Fujii's computation of
$\widetilde{KO}^{-6}(\CP^n)$~\cite[Theorem~2(vi)]{Fujii}
shows that $KO^2(\CP^n)$ is free abelian of rank
$\lceil n/2\rceil$. We include a proof of the torsion-freeness
statement for completeness.

\begin{lemma}
\label{lem:KO}
For every integer $n\geq0$, the group
$KO^2(\CP^n)$ is torsion-free.
\end{lemma}

\begin{proof}
Consider the cohomological Atiyah--Hirzebruch spectral
sequence associated with the skeletal filtration of
$\CP^n$:
\[
E_2^{p,q}
=
H^p(\CP^n;KO^q(\mathrm{pt}))
\Longrightarrow KO^{p+q}(\CP^n).
\]
By real Bott periodicity, the coefficient groups are
\[
KO^q(\mathrm{pt})=
\begin{cases}
\Z,&q\equiv0,-4\pmod8,\\
\Z/2,&q\equiv-1,-2\pmod8,\\
0,&\text{otherwise}.
\end{cases}
\]
Since the cohomology of $\CP^n$ is concentrated in
even degrees, the only potentially nonzero torsion
terms on the diagonal $p+q=2$ occur at
\[
(p,q)=(8j+4,-8j-2),
\]
where $j\geq0$ and $8j+4\leq2n$.

In the Atiyah--Hirzebruch spectral sequence for $KO$-theory,
the differential $d_2:E_2^{p,q}\to E_2^{p+2,q-1}$ is the Steenrod
operation $\mathrm{Sq}^2$ on rows with $q\equiv-1\pmod8$
\cite[Section~3]{Zibrowius}. Thus each torsion term on the diagonal
$p+q=2$ receives the differential
\[
\begin{tikzcd}
H^{8j+2}(\CP^n;\Z/2)
\arrow[r,"\mathrm{Sq}^2"]
&
H^{8j+4}(\CP^n;\Z/2).
\end{tikzcd}
\]

Let $\bar x\in H^2(\CP^n;\Z/2)$ denote the
standard generator, so that
\[
H^*(\CP^n;\Z/2)=\Z/2[\bar x]/(\bar x^{n+1}).
\]
The Cartan formula gives
\[
\mathrm{Sq}^2(\bar x^a)
=
a\bar x^{a+1},
\]
where the coefficient is understood modulo two.
Taking $a=4j+1$, we find
\[
\mathrm{Sq}^2(\bar x^{4j+1})
=
\bar x^{4j+2}.
\]
Thus the incoming differential is surjective
whenever the target torsion term is nonzero.

It follows that every potentially nonzero torsion term
on the diagonal $p+q=2$ disappears on the $E_3$-page.

The remaining terms on this diagonal are torsion-free.
Indeed, the rationalized $KO$-theory spectral sequence
degenerates, by the rational Chern character
\[
KO^m(Y)\otimes\mathbb{Q}
\cong
\bigoplus_{j\in\Z}H^{m+4j}(Y;\mathbb{Q})
\]
for a finite CW complex $Y$.
Hence every subsequent differential has torsion image.
An incoming differential into a torsion-free term
must therefore be zero, while the kernel of an
outgoing differential remains torsion-free.

Consequently, all terms $E_\infty^{p,q}$ with
$p+q=2$ are torsion-free. Since the filtration of
$KO^2(\CP^n)$ is finite and has these groups as its
associated graded pieces, the group $KO^2(\CP^n)$
itself is torsion-free.
\end{proof}

\begin{lemma}[Hopkins--Lin--Shi--Xu]
\label{lem:HLSXKO}
Let $k$ be a positive integer divisible by $4$. Then the composite map
\[
S(k\HH)_+\xrightarrow{c}S^0
\xrightarrow{a_{(2k+2)D}}S^{(2k+2)D}
\]
has nonzero image in $\widetilde{KO}_G^{(2k+2)D}(S(k\HH)_+)$.
\end{lemma}

\begin{proof}
Desuspending the composite by $(2k+2)D$ gives the map
\[
S^{-(2k+2)D}\wedge S(k\HH)_+
\xrightarrow{\operatorname{id}\wedge c}
S^{-(2k+2)D}
\xrightarrow{S^{-(2k+2)D}\wedge a_{(2k+2)D}}S^0.
\]
In the notation of Hopkins--Lin--Shi--Xu, taking $r=k/4$
identifies this map with $c_{\Pin(2)}(8r+2)^{8r-4}$.
Their calculation in~\cite[Lemma~6.2]{HLSX} asserts
that the induced homomorphism
\[
\begin{aligned}
\widetilde{KO}_G^0(S^0)=RO(G)
&\longrightarrow
\widetilde{KO}_G^0(S^{-(2k+2)D}\wedge S(k\HH)_+)
\end{aligned}
\]
sends the unit $1\in RO(G)$ to a nonzero element.
Under the representation suspension isomorphism
\[
\widetilde{KO}_G^0(S^{-(2k+2)D}\wedge S(k\HH)_+)
\cong \widetilde{KO}_G^{(2k+2)D}(S(k\HH)_+),
\]
this element is exactly $(a_{(2k+2)D}c)^*(1)$.
\end{proof}

\subsection{Nonvanishing of the ordinary invariant}

\begin{theorem}
\label{thm:main}
Let $X$ be a closed, connected, smooth spin
four-manifold with $b_1(X)=0$ and intersection form
\[
Q_X\cong 2k(-E_8)\oplus lH.
\]
Suppose that
\[
k\equiv4\pmod8,\qquad l=2k+3.
\]
Then the Seiberg--Witten invariant of the spin-induced
$\Spin^c$ structure $\s_0$ satisfies
\[
\SW_{X}(\s_0)\neq0.
\]
\end{theorem}

\begin{proof}
The $G$-equivariant Bauer--Furuta invariant of
$X$ determines a normalized Furuta--Mahowald class
\[
\beta\in[S^{k\HH},S^{(2k+3)D}]^G_{\mathcal U}.
\]
By \eqref{eq:A}, the restriction of $\beta$ to $T$
corresponds to a class
\[
\begin{aligned}
\alpha
&\in[S(k\HH)_+,S^{2k+2}]^T\\
&\cong\widetilde\pi_s^{2k+2}(\CP^{2k-1}_+).
\end{aligned}
\]

We first show that $\alpha$ has infinite order.
By Proposition~\ref{prop:transfer},
\[
\tr(\alpha)=\pm a_{(2k+2)D}c
\qquad\text{in }[S(k\HH)_+,S^{(2k+2)D}]^G.
\]
Since $4\mid k$, Lemma~\ref{lem:HLSXKO} shows that the right-hand side is
detected nontrivially by equivariant $KO$-theory:
\[
(a_{(2k+2)D}c)^*(1)\neq0
\qquad\text{in }\widetilde{KO}_G^{(2k+2)D}(S(k\HH)_+).
\]

The action of $T$ on $S(k\HH)$ is free with quotient $\CP^{2k-1}$.
Descent of real vector bundles and Bott periodicity give the following
isomorphisms, since $2k+2\equiv2\pmod8$.
\[
\begin{aligned}
\widetilde{KO}_T^{2k+2}(S(k\HH)_+)
&\cong KO^{2k+2}(\CP^{2k-1})\\
&\cong KO^2(\CP^{2k-1}).
\end{aligned}
\]
The disjoint basepoint accounts for the unreduced $KO$-group of
the quotient. This group is torsion-free by Lemma~\ref{lem:KO}.
Corollary~\ref{cor:detect}, applied with $E=KO$, now shows that
$\alpha$ has infinite order.

Since the stable Hurewicz homomorphism is a rational isomorphism,
we have $h(\alpha)=n x^{k+1}$ for some nonzero integer $n$.
As $l=2k+3$ is odd and $d(k,l)=2k-4$ is positive and even,
the comparison formula~\eqref{eq:compare} gives
\[
\SW_X(\s_0)=\pm n\neq0.
\]
\end{proof}

\begin{proof}[Proof of Corollary~\ref{cor:intro-bound}]
Suppose $k\equiv4\pmod8$. The HLSX bound \eqref{eq:old} gives
$l\geq2k+3$. If equality held, Theorem~\ref{thm:main} would give
$\SW_X(\s_0)\ne0$. On the other hand,
\[
 b^+(X)=2k+3>1,\qquad d_X(\s_0)=2k-4>0.
\]
Theorem~\ref{thm:st} therefore gives $\SW_X(\s_0)=0$, a contradiction.
Thus $l\geq2k+4$. Since $b_2(X)=16k+2l$ and $|\sigma(X)|=16k$,
this is equivalent to
\[
 b_2(X)\geq\frac{10}{8}|\sigma(X)|+8.
\]
Together with the HLSX bounds in the other congruence classes,
this gives $l\geq L_{\mathrm{ST}}(k)$ as in \eqref{eq:newbound}.
\end{proof}

\subsection{An arithmetic refinement}
\label{sec:arithmetic}

The nonvanishing statement of Theorem~\ref{thm:main} suffices
for the geography bound. The restriction--transfer argument
also yields a congruence for the Seiberg--Witten invariant.
We record it for its independent interest and will not use it
in the remainder of the paper.

\begin{corollary}
\label{cor:cong}
For $k\equiv4\pmod8$, let $m_k$ be the positive
generator of the image of the ordinary Hurewicz
homomorphism
\[
h:\widetilde\pi_s^{2k+2}(\CP^{2k-1}_+)
\longrightarrow
H^{2k+2}(\CP^{2k-1};\Z)\cong\Z.
\]
If a smooth spin four-manifold $X$ with $b_1(X)=0$
realizes the level $(k,2k+3)$, then
\[
\SW_{X}(\s_0)
\equiv m_k\pmod{2m_k}.
\]
\end{corollary}

\begin{proof}
Set $l=2k+3$ and write
\[
A_{k,l}
=
[S^{k\HH},S^l]^T
\cong\widetilde\pi_s^{l-1}(\CP^{2k-1}_+).
\]
Since the ordinary Hurewicz homomorphism is a
rational isomorphism, its image has finite index
in $\Z$, and
\[
A_{k,l}/\operatorname{Tor}(A_{k,l})\cong\Z.
\]

The nontrivial element $j$ of $G/T$ acts as an
involution on $A_{k,l}$. Since $\beta$ is
$G$-equivariant, its restriction is fixed by
this involution:
\[
j\cdot\res\beta=\res\beta.
\]
The proof of Theorem~\ref{thm:main} shows that
$\res\beta$ has infinite order. Therefore the
induced involution on the free rank-one quotient
of $A_{k,l}$ must be the identity. In particular,
\[
h(jz)=h(z)
\qquad\text{for every }z\in A_{k,l}.
\]

Identify the target of $h$ with $\Z$ and suppose, for contradiction,
that $h(\res\beta)=2a m_k$ for some $a\in\Z$. By the definition of
$m_k$, we can choose $z\in A_{k,l}$ with $h(z)=a m_k$.
Consider the equivariant stable class
\[
\beta'=\beta-\tr(z)
\in[S^{k\HH},S^{lD}]^G,
\]
working in a complete universe if necessary.
By \eqref{eq:mackey}, $\res\tr(z)=z+jz$. Consequently,
\[
\begin{aligned}
h(\res\beta')
&=h(\res\beta)-h(z)-h(jz)\\
&=2a m_k-2a m_k\\
&=0.
\end{aligned}
\]

We claim that $\beta'$ is still normalized.
Indeed, by the projection formula for the transfer,
\[
\tr(z)a_{k\HH}
=
\tr\bigl(z\,\res(a_{k\HH})\bigr).
\]
The class inside the transfer belongs to
$[S^0,S^l]^T$, which is zero by connectivity.
It follows that
\[
\begin{aligned}
\beta'a_{k\HH}
&=\beta a_{k\HH}-\tr(z)a_{k\HH}\\
&=a_{lD}.
\end{aligned}
\]
Thus $\beta'$ is a normalized Furuta--Mahowald
class whose circle Hurewicz image is zero.
This contradicts the combination of Corollary~\ref{cor:detect} and
Lemmas~\ref{lem:KO} and~\ref{lem:HLSXKO}, which imply that the
circle restriction of every normalized class at this level has
infinite order.

The Hurewicz coefficient must therefore be an
odd multiple of $m_k$. By the comparison formula
\eqref{eq:compare},
\[
\SW_{X}(\s_0)
\equiv m_k\pmod{2m_k}.
\]
The ambiguity of the overall sign does not affect
this congruence.
\end{proof}

The determination of the integers $m_k$ is a further
arithmetic problem in stable cohomotopy theory.

\section{Sharpness of the abstract obstruction}
\label{sec:sharp}

In this section, we prove Theorem~\ref{thm:intro-sharp}, which
establishes the optimality of the bound $l\geq L_{\mathrm{ST}}(k)$
among obstructions obtained by imposing ordinary simple type on a
single Furuta--Mahowald class. The essential step is to construct
simple-type-compatible classes at the remaining HLSX boundary levels.
For $k\equiv3,7\pmod8$, this construction uses the quaternionic Hopf map.

\begin{proof}[Proof of Theorem~\ref{thm:intro-sharp}]
Necessity follows from the HLSX bound~\cite[Theorem~1.21]{HLSX}
and the nonvanishing argument in the proof of Theorem~\ref{thm:main}.

Conversely, suppose that $l\geq L_{\mathrm{ST}}(k)$. We construct a
simple-type-compatible class in each of the following three cases.

\smallskip
\noindent\emph{Case 1. $l>L(k)$.}
By~\cite[Theorem~1.21 and Remark~1.18]{HLSX}, there exists a
normalized class
\[
 \beta_0:S^{k\HH}\longrightarrow S^{L(k)D}
\]
in our chosen universe. Postcomposition with the Euler map gives
a normalized class
\[
 S^{k\HH}
 \xrightarrow{\beta_0}S^{L(k)D}
 \xrightarrow{\operatorname{id}\wedge a_{(l-L(k))D}}
 S^{lD}.
\]
Since $(l-L(k))D$ restricts to a positive-dimensional trivial
representation of $T$, the second map becomes null-homotopic upon
restriction to $T$. The composite therefore has trivial circle
restriction and is simple-type-compatible.

\smallskip
\noindent\emph{Case 2. $l=L(k)$ and $k\equiv0,1,2,5,6\pmod8$.}
In these congruence classes $L(k)$ is even, so
\[
 H^{L(k)-1}(\CP^{2k-1};\Z)=0.
\]
Thus every normalized class at this level is simple-type-compatible.
Such a class exists by~\cite[Theorem~1.21]{HLSX}.

\smallskip
\noindent\emph{Case 3. $l=L(k)$ and $k\equiv3,7\pmod8$.}
Here $L(k)=2k+3$. Since $k-1\equiv2,6\pmod8$, we have
$L(k-1)=2k$. Hence there exists a normalized class
\[
 \gamma:S^{(k-1)\HH}\longrightarrow S^{2kD}.
\]
The rational Hurewicz isomorphism and the vanishing of
$H^{2k-1}(\CP^{2k-3};\mathbb Q)$ imply that
\[
 [S^{(k-1)\HH},S^{2k}]^T
 \cong
 \widetilde\pi_s^{2k-1}(\CP^{2k-3}_+)
\]
is a torsion group. In particular, $\res\gamma$ is torsion.

Consider the quaternionic Hopf map
\[
 \HH\longrightarrow\operatorname{Im}\HH,\qquad
 v\longmapsto\bar v i v.
\]
With our convention that $G$ acts on $\HH$ by left multiplication,
this map is $T$-invariant and changes sign under $j$.
Since $|\bar v i v|=|v|^2$, it is proper and extends to a based
$G$-equivariant map
\[
 \eta:S^{\HH}\longrightarrow S^{3D}.
\]
The equality $\eta(0)=0$ implies that $\eta$ is normalized.
Consequently the smash product
\[
 \gamma\wedge\eta:
 S^{k\HH}\longrightarrow S^{(2k+3)D}
\]
is normalized. By bilinearity of the stable smash product,
$\res(\gamma\wedge\eta)=(\res\gamma)\wedge(\res\eta)$ is torsion.
Its ordinary Hurewicz image therefore vanishes, as required.
\end{proof}

\paragraph{Remark.}
Theorem~\ref{thm:intro-sharp} determines the optimal bound obtainable
from the existence of a single normalized Furuta--Mahowald class
subject to the ordinary simple type constraint. Whether smooth spin
four-manifolds realize the corresponding intersection forms is a
separate question. In Section~\ref{sec:bf-simple} we examine additional
constraints on classes arising from monopole maps.

\section{Bauer--Furuta simple type and further geography bounds}
\label{sec:bf-simple}

In positive expected dimension, ordinary simple type forces the
Hurewicz image of the circle class to vanish, leaving open the
possibility that the class is nonzero torsion. We study two
hypotheses on the Bauer--Furuta invariant that restrict this
possibility. BF blowup simple type forces the circle class to
vanish on a projective hyperplane. We determine exactly which
levels admit a normalized class satisfying this condition.
We then derive a further geography bound under a separate
hypothesis on the expected dimension of the spin invariant.

Let $k\geq2$ and $l>1$. For any normalized Furuta--Mahowald class
$\beta$ of level $(k,l)$, write $\alpha$ for the class corresponding
to $\res\beta$ under \eqref{eq:A}. In the geometric applications,
$X$ denotes a closed, connected, oriented, smooth spin four-manifold
with $b_1(X)=0$ and intersection form \eqref{eq:form}. In this case
we write $\beta_X=\operatorname{BF}_G(X,\s_0)$ and $\alpha_X$
for the class associated to $\res\beta_X=\operatorname{BF}_T(X,\s_0)$.

\subsection{The blowup formula and the hyperplane obstruction}

A class $K\in H^2(X;\Z)$ is \emph{BF basic} if $K=c_1(\s)$ for
some $\s$ with $\operatorname{BF}_T(X,\s)\ne0$. Put
$\widehat X=X\#\overline{\CP^2}$ and let $E$ be the Poincar\'e
dual of the exceptional sphere. Following
\cite[Definition~4.2]{BFsimple}, $X$ has \emph{BF blowup simple type}
if, for each BF basic class $K$ of $X$, the only possible BF basic
classes of $\widehat X$ of the form $K+jE$ have $j=\pm1$.

Let $\widehat{\s}_3$ be the connected sum of $\s_0$ with the
$\Spin^c$ structure on $\overline{\CP^2}$ of first Chern class
$3E$. The complex Dirac index of this summand is $(-9+1)/8=-1$.
Bauer's connected sum formula~\cite[Corollary~4.2]{BauerII}
therefore gives, up to sign,
\[
 \operatorname{BF}_T(\widehat X,\widehat{\s}_3)
 =(\res\beta_X)\circ
 \bigl(S^{(2k-1)\C}\hookrightarrow S^{2k\C}\bigr).
\]
Here $\C$ is the standard complex representation of $T$.
Let $i:\CP^{2k-2}\hookrightarrow\CP^{2k-1}$ be the inclusion of
a projective hyperplane. Naturality of the cofiber sequence and
the circle quotient in \eqref{eq:A} gives the identification
\begin{equation}\label{eq:bf-hyperplane}
 \operatorname{BF}_T(\widehat X,\widehat{\s}_3)
 \ \longleftrightarrow\ \pm i^*\alpha_X\in\widetilde\pi_s^{l-1}(\CP^{2k-2}_+).
\end{equation}
See also~\cite[Remark~2.12]{BFsimple}.

Suppose that $X$ has BF blowup simple type, as conjectured in
\cite[Conjecture~1.22(1)]{BFsimple}. If $\alpha_X\ne0$, then $0$ is
BF basic on $X$, so $3E$ cannot be BF basic on $\widehat X$.
Thus $i^*\alpha_X=0$ by \eqref{eq:bf-hyperplane}. This vanishing
is automatic when $\alpha_X=0$.

We now study the condition $i^*\alpha=0$ for an arbitrary normalized
class $\beta$. The following observation will also be used in
Section~\ref{sec:bf-dimension}.

\begin{lemma}[Nonvanishing at the HLSX boundary]\label{lem:bf-boundary}
For $k\geq2$, every normalized Furuta--Mahowald class of level
$(k,L(k))$ has nonzero circle restriction.
\end{lemma}

\begin{proof}
If $\res\beta=0$, Proposition~\ref{prop:transfer} gives
$a_{(L(k)-1)D}c=0$ on $S(k\HH)_+$. By exactness of
\eqref{eq:cofiber} for $k\HH$, the Euler map $a_{(L(k)-1)D}$
then factors through $a_{k\HH}$. Such a factorization gives a
normalized class at level $(k,L(k)-1)$, contrary to \eqref{eq:old}.
\end{proof}

\begin{proposition}[Hyperplane obstruction]\label{prop:bf-bound}
Let $k\geq2$ and $l>1$. If a normalized Furuta--Mahowald class
of level $(k,l)$ has circle class $\alpha$ satisfying $i^*\alpha=0$,
then
\begin{equation}\label{eq:bf-bound}
 l\geq L_{\mathrm{BF}}(k):=L(k)+
 \begin{cases}
  1& k\equiv1,4\pmod8,\\
  0& \text{otherwise}.
 \end{cases}
\end{equation}
\end{proposition}

\begin{proof}
Since the cofiber of $i_+$ is $S^{4k-2}$, the vanishing of
$i^*\alpha$ implies that $\alpha$ factors stably through the
collapse onto the top cell. If $d(k,l)>0$, then $l-1<4k-2$,
so $h(\alpha)=0$. Thus $\beta$ is simple-type-compatible, and
Theorem~\ref{thm:intro-sharp} gives $l\geq L_{\mathrm{ST}}(k)$.
This proves the assertion for $k=2$.

For $k\geq3$, precompose $\beta$ with the inclusion
$S^{(k-1)\HH}\hookrightarrow S^{k\HH}$. The resulting class
is normalized at level $(k-1,l)$, since the inclusion carries
$a_{(k-1)\HH}$ to $a_{k\HH}$. Its circle class is the pullback
of $\alpha$ along
\[
 \CP^{2k-3}\hookrightarrow\CP^{2k-2}
 \xrightarrow{i}\CP^{2k-1},
\]
where we choose the hyperplane to contain the projectivization of
$(k-1)\HH$. This pullback vanishes. The HLSX bound gives
$l\geq L(k-1)$, and Lemma~\ref{lem:bf-boundary} rules out equality.
Combining the two bounds gives
\[
 l\geq\max\{L_{\mathrm{ST}}(k),L(k-1)+1\}=L_{\mathrm{BF}}(k).
\]
Indeed, by \eqref{eq:old} and \eqref{eq:newbound}, the second
term exceeds the first precisely when $k=8m+1$ with $m\geq1$,
in which case $L(k-1)=L(k)=16m+4$.
\end{proof}

\begin{corollary}[Geography under BF blowup simple type]
\label{cor:bf-bound}
If $X$ has BF blowup simple type, then $l\geq L_{\mathrm{BF}}(k)$.
In particular, under this hypothesis the levels
$(8m+1,16m+4)$, $m\geq1$, are excluded in addition to those
excluded by \eqref{eq:newbound}.
\end{corollary}

\begin{proof}
The blowup formula \eqref{eq:bf-hyperplane} and BF blowup simple
type give $i^*\alpha_X=0$.
Proposition~\ref{prop:bf-bound} now applies.
\end{proof}

\paragraph{The level $(9,20)$.}
At this level the spin Seiberg--Witten invariant vanishes because
the expected dimension is odd. Yet $L_{\mathrm{BF}}(9)=21$, so
Proposition~\ref{prop:bf-bound} forces $i^*\alpha\ne0$ for every
normalized class at $(9,20)$. Any smooth realization would therefore
satisfy $\operatorname{BF}_T(\widehat X,\widehat{\s}_3)\ne0$ in
expected dimension $15-2=13$. In particular, such a manifold could
not contain an immersed sphere of square zero representing a class
of infinite order, with exactly one positive double point and any
number of negative double points. The existence of such a sphere
would imply BF blowup simple type by~\cite[Theorem~1.13]{BFsimple}.

\paragraph{BF homogeneous type of the blowup.}
The bound $l\geq L_{\mathrm{BF}}(k)$ also follows if $\widehat X$
has \emph{BF homogeneous type}, meaning that all its nonzero BF
invariants occur in a single expected dimension
\cite[Definition~3.7]{BFsimple}. Indeed, if the $3E$ lift has
nonzero invariant, then so does the $E$ lift by the blowup formula.
Their expected dimensions differ by two. Hence BF homogeneous
type of $\widehat X$ forces $i^*\alpha_X=0$, and
Proposition~\ref{prop:bf-bound} applies.

\subsection{Sharpness of the hyperplane obstruction}

We prove the converse of Proposition~\ref{prop:bf-bound} for
abstract normalized classes. The key step is to express the
vanishing of the hyperplane restriction in terms of the Mahowald
line computed by HLSX.

Put $q=l-1$, $N=4k-2$, and $Y=S(k\HH)$. In the cell structure
of~\cite[Section~2.1]{HLSX}, $Y/G$ is the $N$-skeleton of $BG$
and has a single top cell. Let $Y'$ be the inverse image in $Y$
of the $(N-1)$-skeleton of $Y/G$, and let $c:Y_+\to S^0$ be
the collapse map. For the real line bundle $\lambda$ over $BG$
associated to $D$, write $M(q)$ for the largest integer $n$ such
that the HLSX map $c(q):\operatorname{Th}(-q\lambda)\to S^0$
is null on the $n$-skeleton~\cite[Definition~2.3]{HLSX}.

\begin{lemma}[Hyperplane restriction and the Mahowald line]
\label{lem:bf-equivalence}
For $k\geq2$ and $l>1$, the following conditions are equivalent.
\begin{enumerate}
\renewcommand{\labelenumi}{\textup{(\roman{enumi})}}
\item There exists a normalized Furuta--Mahowald class of level
$(k,l)$ whose circle class $\alpha$ satisfies $i^*\alpha=0$.
\item The composite $a_{qD}c$ restricts to zero in $[Y'_+,S^{qD}]^G$.
\item $M(q)\geq N-1-q$, or equivalently $M(l-1)\geq4k-l-2$.
\end{enumerate}
\end{lemma}

\begin{proof}
We first compare two CW structures on $Y/T=\CP^{2k-1}$.
In the standard structure the $(N-1)$-skeleton is the hyperplane
$\CP^{2k-2}$. In the structure lifted along the double cover
$Y/T\to Y/G$, the $(N-1)$-skeleton is $Y'/T$.
By cellular approximation, the inclusion of either skeleton into
$Y/T$ factors up to homotopy through the other. Thus
\[
 i^*\alpha=0 \quad\Longleftrightarrow\quad
 \alpha|_{Y'/T}=0.
\]

\emph{(i) implies (ii).}
Under the natural free circle quotient identification in \eqref{eq:A},
the restriction of $\alpha$ to $Y'_+$ is therefore zero.
Naturality of the transfer and Proposition~\ref{prop:transfer} give
\[
 (a_{qD}c)|_{Y'_+}=\pm\tr(\alpha|_{Y'_+})=0.
\]

\emph{(ii) implies (i).}
We work in the chosen universe $\mathcal U$.
By exactness for $Y'_+\to Y_+\to Y/Y'$, the map $a_{qD}c$
factors stably through $Y/Y'\cong G_+\wedge S^N$. The latter
identification follows by trivializing the principal $G$-bundle
over the characteristic disk of the top cell. Put $P=G/T$.
On maps out of this free cell, orbit adjunction identifies
postcomposition with the fold with addition in the bottom row of
\[
\begin{tikzcd}[column sep=large]
{[G_+\wedge S^N,P_+\wedge S^{qD}]^G}
  \arrow[r,"\mathrm{fold}_*"] \arrow[d,"\cong"']
 & {[G_+\wedge S^N,S^{qD}]^G} \arrow[d,"\cong"]\\
{[S^N,S^q]\oplus[S^N,S^q]} \arrow[r,"+"]
 & {[S^N,S^q].}
\end{tikzcd}
\]
The bottom map is surjective. Lifting the factor on $Y/Y'$ and
precomposing with the quotient map gives a stable $G$-map
\[
 f:Y_+\longrightarrow P_+\wedge S^{qD},
 \qquad \mathrm{fold}\circ f=a_{qD}c,\qquad f|_{Y'_+}=0.
\]
Use $f$ and $a_{qD}$ as the first two vertical maps in the diagram
of Proposition~\ref{prop:transfer}. After a common suspension in
$\mathcal U$, the left square commutes up to equivariant homotopy.
The induced map of mapping cones gives, after desuspension,
a class $\beta$ satisfying $\beta a_{k\HH}=a_{lD}$.
Projecting the rightmost square after restriction to $T$ onto
the identity coset gives
\[
 (\Sigma f_+)\partial_{k\HH}=\pm\res\beta,
\]
where $f_+$ is the corresponding component of $\res f$.
Thus $\alpha=\pm f_+$ under \eqref{eq:A}. Since $f|_{Y'_+}=0$,
we obtain $\alpha|_{Y'/T}=0$ and hence $i^*\alpha=0$.

\emph{(ii) is equivalent to (iii).}
Since $Y'$ is free, the orbit identification used in the proof of
\cite[Proposition~2.2]{HLSX} gives a natural isomorphism
\[
 [Y'_+,S^{qD}]^G
 \cong [\operatorname{Th}(-q\lambda|_{Y'/G}),S^0].
\]
One may pass to a complete universe here, since change of universe
induces an isomorphism on maps from free cells by orbit adjunction
and hence on maps from finite free $G$-complexes by cellular induction.
Under this isomorphism $(a_{qD}c)|_{Y'_+}$ corresponds to the
restriction of $c(q)$ to the Thom spectrum over $Y'/G$.
The virtual bundle $-q\lambda$ shifts cell dimensions by $-q$,
so this spectrum is the $(N-1-q)$-skeleton of
$\operatorname{Th}(-q\lambda)$. The equivalence follows from
the definition of $M(q)$.
\end{proof}

\begin{theorem}[Sharpness of the hyperplane obstruction]
\label{thm:bf-sharp}
For $k\geq2$ and $l>1$, a normalized Furuta--Mahowald class of
level $(k,l)$ with $i^*\alpha=0$ exists if and only if $l\geq L_{\mathrm{BF}}(k)$.
\end{theorem}

\begin{proof}
Necessity follows from Proposition~\ref{prop:bf-bound}.
For sufficiency, suppose $l\geq L_{\mathrm{BF}}(k)$.
If $l>L(k)$, postcomposition with an Euler map as in
Section~\ref{sec:sharp} gives a normalized class with $\alpha=0$.
It remains to construct classes at $l=L(k)$ for
$k\not\equiv1,4\pmod8$.
By Lemma~\ref{lem:bf-equivalence}, it suffices to show that
$M(q)\geq N-1-q$ at these levels.

Write $k=8m+r$ with $m\geq0$ and $1\leq r\leq8$. For the six remaining residue
classes, substituting $l=L(k)$ from \eqref{eq:old} gives
\[
\begin{array}{c|rrrrrr}
 r & 2 & 3 & 5 & 6 & 7 & 8\\ \hline
 q-16m & 5 & 8 & 11 & 13 & 16 & 19\\
 N-1-q-16m & 0 & 1 & 6 & 8 & 9 & 10
\end{array}
\]
By the reduction in~\cite[Section~2.2]{HLSX}, it suffices to check
the lower bound at the prime $2$. For $r=2,3,6,7,8$,
\cite[Corollary~2.8]{HLSX} gives $M(q)\geq N-1-q$.
In particular, for $r=8$ we have $q=8(2m+1)+4+7$, so the bound is
$M(q)\geq8(2m+1)+2=16m+10$, including $M(19)\geq10$ when $m=0$.
For $r=5$, the integer $2m+1$ is odd, so
\cite[Corollary~2.22]{HLSX} gives
\[
 M\bigl(8(2m+1)+3\bigr)\geq8(2m+1)-2=16m+6=N-1-q.
\]
Thus condition~\textup{(iii)} of Lemma~\ref{lem:bf-equivalence}
holds in all the required cases.
\end{proof}

Theorem~\ref{thm:bf-sharp} determines the optimal bound obtainable
from the condition $i^*\alpha=0$ on a single normalized class.
The existence of such a class does not imply that a smooth spin
four-manifold of BF blowup simple type realizes the level $(k,l)$.

\subsection{A further bound under a dimension hypothesis}
\label{sec:bf-dimension}

The level $(5,12)$ illustrates the distinction between the vanishing
of $i^*\alpha$ and that of $\alpha$.
Since $L_{\mathrm{BF}}(5)=L(5)=12$, Theorem~\ref{thm:bf-sharp}
gives a normalized class with $i^*\alpha=0$. Nevertheless,
Lemma~\ref{lem:bf-boundary} shows that every normalized class at
this level has $\alpha\ne0$. Each such $\alpha$ is torsion, since
$H^{11}(\CP^9;\Z)=0$ and the stable Hurewicz map is a rational
isomorphism. A smooth realization would therefore have a nonzero
spin Bauer--Furuta invariant in expected dimension seven.

Motivated by the dimension bound in Condition~$(*)$
of~\cite[Section~1.1]{BFsimple}, we consider the following
hypothesis on the chosen spin structure.

\begin{hypothesis}[Dimension bound for the spin invariant]
\label{hyp:bf-dimension}
The circle-equivariant Bauer--Furuta invariant of $X$ satisfies
\begin{equation}\label{eq:bf-dimension}
 \operatorname{BF}_T(X,\s_0)\ne0
 \quad\Longrightarrow\quad d_X(\s_0)\leq3.
\end{equation}
\end{hypothesis}

This hypothesis holds if $X$ has $d$-dimensional BF homogeneous
type for some $d\leq3$. The BF homogeneous type conjecture
\cite[Conjecture~1.22(2)]{BFsimple} leaves $d$ unspecified.
The connected sums of two, three, and four K3 surfaces have
nonzero spin Bauer--Furuta invariants in expected dimensions
one, two, and three, respectively~\cite[Proposition~4.5]{BauerII}.

The following consequence of Hypothesis~\ref{hyp:bf-dimension}
does not require BF blowup simple type.

\begin{corollary}\label{cor:bf-dimension}
If $k\geq4$ and $X$ satisfies Hypothesis~\ref{hyp:bf-dimension},
then $l\geq L(k)+1$. In particular, under this hypothesis
$l\geq13$ when $k=5$.
\end{corollary}

\begin{proof}
By \eqref{eq:old}, it suffices to exclude $l=L(k)$.
At this level Lemma~\ref{lem:bf-boundary} gives
$\operatorname{BF}_T(X,\s_0)\ne0$, whereas
\[
 d_X(\s_0)=2k-\delta(k)-1
\]
equals $4$ for $k=4$ and is at least $2k-5\geq5$ for $k\geq5$.
This contradicts \eqref{eq:bf-dimension}.
\end{proof}

The proof of
Corollary~\ref{cor:bf-dimension} uses \eqref{eq:bf-dimension}
only at the HLSX boundary. As the example $(5,12)$ shows,
establishing this vanishing there requires information beyond
the hyperplane restriction of a single normalized class.

Table~\ref{tab:bf-bounds} compares the conditional bounds with
the bounds of Sections~\ref{sec:previous} and~\ref{sec:general}
and the prediction of the $11/8$ conjecture.

\begin{center}
\begin{minipage}{\linewidth}
\centering
\small
\begin{tabular}{@{}llc@{}}
\toprule
Result or hypothesis & Lower bound for $l$ & Range \\
\midrule
HLSX & $L(k)$ & $k\geq2$ \\
Seiberg--Witten simple type & $L_{\mathrm{ST}}(k)$ & $k\geq2$ \\
\midrule
BF blowup simple type (conditional) & $L_{\mathrm{BF}}(k)$ & $k\geq2$ \\
Dimension bound (Hypothesis~\ref{hyp:bf-dimension}, conditional) & $L(k)+1$ & $k\geq4$ \\
\midrule
$11/8$ conjecture & $3k$ & $k\geq2$ \\
\bottomrule
\end{tabular}
\captionof{table}{Lower bounds for $l$ at fixed $k\geq2$. Each conditional
bound assumes only the additional hypothesis in its row.}
\label{tab:bf-bounds}
\end{minipage}
\end{center}

\section*{Declaration of AI-assisted research and writing}

The authors made extensive use of OpenAI's ChatGPT in the course of
this research. In addition to assisting with the preparation of the
manuscript, ChatGPT contributed to the exploration of mathematical
ideas, the development of proof strategies, and the identification
of potential gaps in the arguments.

\end{document}